\documentclass[twoside,leqno,11pt, A4]{amsart}
\usepackage{amsfonts}
\usepackage{amsmath}
\usepackage{amscd}
\usepackage{amssymb}
\usepackage{amsthm}
\usepackage{amsrefs}
\usepackage{latexsym}
\usepackage{mathrsfs}
\usepackage{bbm}
\usepackage{enumerate}
\usepackage{color}
\begin{document}

\newtheorem{theorem}[subsection]{Theorem}
\newtheorem{proposition}[subsection]{Proposition}
\newtheorem{lemma}[subsection]{Lemma}
\newtheorem{corollary}[subsection]{Corollary}
\newtheorem{conjecture}[subsection]{Conjecture}
\newtheorem{prop}[subsection]{Proposition}
\numberwithin{equation}{section}
\newcommand{\mr}{\ensuremath{\mathbb R}}
\newcommand{\mc}{\ensuremath{\mathbb C}}
\newcommand{\dif}{\mathrm{d}}
\newcommand{\intz}{\mathbb{Z}}
\newcommand{\ratq}{\mathbb{Q}}
\newcommand{\natn}{\mathbb{N}}
\newcommand{\comc}{\mathbb{C}}
\newcommand{\rear}{\mathbb{R}}
\newcommand{\prip}{\mathbb{P}}
\newcommand{\uph}{\mathbb{H}}
\newcommand{\fief}{\mathbb{F}}
\newcommand{\majorarc}{\mathfrak{M}}
\newcommand{\minorarc}{\mathfrak{m}}
\newcommand{\sings}{\mathfrak{S}}
\newcommand{\fA}{\ensuremath{\mathfrak A}}
\newcommand{\mn}{\ensuremath{\mathbb N}}
\newcommand{\mq}{\ensuremath{\mathbb Q}}
\newcommand{\half}{\tfrac{1}{2}}
\newcommand{\f}{f\times \chi}
\newcommand{\summ}{\mathop{{\sum}^{\star}}}
\newcommand{\chiq}{\chi \bmod q}
\newcommand{\chidb}{\chi \bmod db}
\newcommand{\chid}{\chi \bmod d}
\newcommand{\sym}{\text{sym}^2}
\newcommand{\hhalf}{\tfrac{1}{2}}
\newcommand{\sumstar}{\sideset{}{^*}\sum}
\newcommand{\sumprime}{\sideset{}{'}\sum}
\newcommand{\sumprimeprime}{\sideset{}{''}\sum}
\newcommand{\shortmod}{\ensuremath{\negthickspace \negthickspace \negthickspace \pmod}}
\newcommand{\V}{V\left(\frac{nm}{q^2}\right)}
\newcommand{\sumi}{\mathop{{\sum}^{\dagger}}}
\newcommand{\mz}{\ensuremath{\mathbb Z}}
\newcommand{\leg}[2]{\left(\frac{#1}{#2}\right)}
\newcommand{\muK}{\mu_{\omega}}
\newcommand{\seteq}{:=}
\newcommand{\odd}{\mathrm{\ primary}}

\title[Murmurations of quadratic twists of modular $L$-functions]{Murmurations of quadratic twists of modular $L$-functions}


\author[Y. Dong]{Yanjun Dong}
\address{School of Mathematical Sciences, Beihang University, Beijing 100191, China}
\email{dongyanjunmath@163.com}

\author[P. Gao]{Peng Gao}
\address{School of Mathematical Sciences, Beihang University, Beijing 100191, China}
\email{penggao@buaa.edu.cn}

\begin{abstract}
In this paper, we evaluate the murmuration density for the family of quadratic twists of modular $L$-functions under the generalized Riemann hypothesis. 
\end{abstract}

\maketitle

\noindent {\bf Mathematics Subject Classification (2010)}: 11L40, 11R42  \newline

\noindent {\bf Keywords}: murmuration density, quadratic Dirichlet characters,  modular $L$-functions

\section{Introduction}

Using machine learning algorithms,  Y.-H. He, K.-H. Lee, T. Oliver and A. Pozdnyakov \cite{HLOP25} discovered an amazing oscillation phenomenon in
the averages of Frobenius traces for certain families of elliptic curves, which is then termed a murmuration,  as visually  it is similar to the swarming patterns of flocks of birds. The first theoretical confirmation on the existence of murmurations was provided by N. Zubrilina in \cite{Zubrilina25} (note that the preprint of \cite{Zubrilina25} appeared on the arxiv in 2023) for the family of self-dual holomorphic newforms, by considering only a short average over conductors so that the result illustrate correlations for an individual prime. 

  A notion of murmuration density was introduced by P. Sarnak in \cite{Sarnak23} that takes into account additional averaging over primes. Moreover,  it is indicated in \cite{Sarnak23} that there is a close relationship between murmurations and the one-level density of low-lying zeros of families of $L$-functions introduced in \cites{KS1, K&S}. In fact, when seeking the one-level density of a family of $L$-functions over analytical conductors up to $N$, one needs to evaluate sums over primes up to the scale of $N^{\theta}$ for some real $\theta>0$. Then there is a phase transition at some $\theta=\theta_0$ and the murmuration density interpolates the phase transition range. In \cite{LOP25}, K.-H. Lee, T. Oliver and A. Pozdnyakov calculated the murmuration density for the family of quadratic Dirichlet characters under the generalized Riemann hypothesis (GRH), demonstrating  that the corresponding murmuration density reveals the phase transition range from the one-level density side.
  
 It is the aim of this paper to extend the above mentioned result in \cite{LOP25} to the family of quadratic twists of modular $L$-functions. For this, we fix a holomorphic Hecke eigenform $f$ of weight $\kappa \equiv 0 \pmod 4$ for the full modular group $SL_2 (\mathbb{Z})$. We write the Fourier expansion of $f$ at infinity as
\[
f(z) = \sum_{n=1}^{\infty} \lambda_f (n) n^{(\kappa -1)/2} e(nz), \quad \mbox{where} \quad e(z) = \exp (2 \pi i z).
\]

  We reserve the letter $p$ for a prime number throughout the paper. We denote $\mu$ the M\"obius function on $\mz$. We also denote $\chi_{k}$ the quadratic symbol $\leg {k}{\cdot}$ for any $k \in \mz$ and we note that (see \cite[Theorem 9.13]{MVa1}) when $d$ is odd and square-free, the symbol $\chi_{8d}$ is a  primitive Dirichlet character modulo $|8d|$. 

  Let $\Phi(t)$ be a non-negative smooth function with compact support on the set of positive real numbers. We then define for $y, \delta>0$,
\begin{align*}
\begin{split}
M_{\Phi,f}(y,X,\delta)=\frac{\log X}{X^{1+\delta}}\sum_{\substack{p \in[yX,yX+X^{\delta}] \\ (p,2)=1 }}\sum_{\substack{d \\ (d,2)=1}}\mu^2(d) \Phi\left(\frac{d}{X}\right)  \leg{8d}{p}\lambda^2_f(p)\sqrt{p}.
\end{split}
\end{align*}
  Note that our $M_{\Phi,f}(y,X,\delta)$ differs from the quantity $M_{\Phi}(y,X,\delta)$ defined in \cite[(1.5)]{LOP25} by an extra factor $\lambda^2_f(p)$. For any Dirichlet character $\chi$, let $L(s, f \otimes f, \chi)$ be the twisted Rankin-Selberg $L$-function associated to $f$ defined in \eqref{Fdef} below. We note from our discussions in Section \ref{sec:cusp form} below that $M_{\Phi,f}(y,X,\delta)$ is the study for the murmuration of the family $\{ L(s, f \otimes f, \chi_{8d}):  d \in \mz, (d,2) =1, \; d \; \mbox{square-free} \}$. 
    
  Our main result evaluates $M_{\Phi,f}(y,X,\delta)$ in the limit case of $X \rightarrow \infty$.   
\begin{theorem}
\label{quadraticmainthm}
 With the notation as above and assuming the truth of GRH. We have for fixed $y\in\mathbb{R}_{>0}$ and $\delta\in(\frac34,1)$,  
\begin{align}
\label{quaddensity}
 M_{\Phi,f} (y, \delta) \seteq \lim_{X\rightarrow\infty}M_{\Phi,f}(y,X,\delta) = \frac{1}{4}\sum_{\substack {(l,2)=1 }} \frac {\mu(l)}{l^2}\sum_{\substack{k \in
   \mz \\ k \neq 0  }}(-1)^{k}   \widetilde{\Phi}\left(\frac {k^2}{2yl^2}\right),
\end{align}
  where for $t>0$, $\widetilde{\Phi}$ is defined as
\begin{align}
\label{tildeWdef}
   \widetilde{\Phi}(t)= \int_{-\infty}^\infty \left(\cos(2\pi t x)+ \sin(2\pi t x)\right)\Phi(x)dx.
\end{align}
  In particular, we have
\begin{equation}
\label{eq.1leveldensity1}
\lim_{y\rightarrow0^+} M_{\Phi,f}(y, \delta)
=0, \quad \text{ and } \quad   \lim_{y\rightarrow \infty} M_{\Phi,f}(y, \delta) =-\frac 2 {\pi^2} \widetilde \Phi(0). 
\end{equation}
\end{theorem}

  We note from \eqref{quaddensity} and \cite[Theorem 1.2]{LOP25} that we have $M_{\Phi,f} (y, \delta)=M_{\Phi} (y, \delta)=\lim_{X\rightarrow\infty}M_{\Phi}(y,X,\delta)$, where $M_{\Phi}(y,X,\delta)$ is the quantity defined in \cite[(1.5)]{LOP25}. It follows from this and  \cite[(1.9)]{LOP25} that we have
\begin{align*}
\begin{split}
 M_{\Phi,f} (y, \delta) =& \int\limits^{\infty}_{0}\Phi(x)M(\frac yx) \dif x,
\end{split} 
\end{align*}
 where 
\begin{align*}
\begin{split}
 M(x)=\frac{\sqrt{2}}{2} \sum_{\substack{l =1 \\ (l, 2) = 1}}^\infty   \frac{\mu(l)}{l^2}\sum_{k =1}^\infty  (-1)^k \cos \left(\frac{\pi k^2 }{l^2x} - \frac{\pi}{4} \right) 
\end{split} 
\end{align*}
  is the Zubrilina density for the family $\{ L(s, f \otimes f, \chi):  d \in \mz, (d,2) =1, \; d \; \mbox{square-free} \}$ according to the terminology introduced in \cite{Sarnak23}.

  The proof of Theorem \ref{quadraticmainthm} makes use of the ideas in \cite{LOP25}. Note that the limits given in \eqref{eq.1leveldensity1} are the same as the ones given in \cite[Corollary 1.3]{LOP25},  which in our case reflect the phase transition range from the corresponding one-level density.

\section{Preliminaries}
\label{sec 2}

\subsection{Cusp form $L$-functions}
\label{sec:cusp form}

    Recall that $f$ is a fixed holomorphic Hecke eigenform $f$ of weight $\kappa \equiv 0 \pmod 4$ for the full modular group $SL_2 (\mathbb{Z})$. For $\Re(s)>1$, the associated modular $L$-function $L(s, f)$ is defined as
\begin{align*}
L(s, f ) &= \sum_{n=1}^{\infty} \frac{\lambda_f(n)}{n^s}
 = \prod_{p} \left(1 + \sum^{\infty}_{i=1}\frac{\lambda_f(p^i)}{p^{is}}\right)=\prod_{p} \left(1 - \frac{\alpha_p }{p^s} \right)^{-1}\left(1 - \frac{\beta_p }{p^s} \right)^{-1}.
\end{align*}
  It follows that $\lambda_f(n)$ is multiplicative and, for any prime $p$ and non-negative integer $m$,
\begin{align} \label{Lambdapkrel}
 \lambda_f(p^m)=\sum^{m}_{j=0}\alpha^{m-j}_p\beta^{j}_p.
\end{align}

Moreover, from Deligne's proof \cite{D} of the Weil conjecture,
\begin{align}
\label{alpha}
|\alpha_{p}|=|\beta_{p}|=1, \quad \alpha_{p}\beta_{p}=1.
\end{align}

 We deduce from \eqref{Lambdapkrel} and \eqref{alpha} that
\begin{align} \label{alphalambdarel}
  \alpha_p+\beta_p=  \lambda_f(p), \quad \mbox{and} \quad \alpha^2_p+\beta^2_p= \lambda^2_f(p)-2=\lambda_f(p^2)-1.
\end{align}

 Furthermore, using \eqref{Lambdapkrel}, \eqref{alpha} and the multiplicativity of $\lambda_f(n)$, we deduce that $\lambda_f(n) \in \mr$, $\lambda_f (1) =1$ and for any $\varepsilon>0$,
\begin{align}
\label{lambdabound}
\begin{split}
  |\lambda_f(n)| \leq d(n) \ll n^{\varepsilon},
\end{split}
\end{align}
 where $d(n)$ is the number of positive divisors $n$ and can be bounded above as in \eqref{lambdabound} using \cite[Theorem 2.11]{MVa1}. In particular, we observe that $|\lambda_f(n)|^2=\lambda^2_f(n) \geq 0$ as $\lambda_f(n)$ is real.
 
  Let $\chi$ be a Dirichlet character modulo $q$, then the twisted symmetric
square $L$-function of $f$  is defined for $\Re(s)>1$ by
\begin{align}
\label{TLsymexp}
\begin{split}
 L(s, \operatorname{sym}^2 f \otimes \chi)=& \prod_p(1-\alpha^2_p\chi(p)p^{-s})^{-1}(1-\chi(p)p^{-s})^{-1}(1-\beta^2_p\chi(p)p^{-s})^{-1} \\
 = & L(2s, \chi^2) \sum_{n \geq 1}\frac {\lambda_f(n^2)\chi(n)}{n^s}.
\end{split}
\end{align}
 By setting $\chi$ to be the principal character modulo $1$ in \eqref{TLsymexp}, we obtain the well-known symmetric square $L$-function $L(s, \operatorname{sym}^2 f)$ of $f$. 
 
 A result of G. Shimura \cite{Shimura} implies that $L(s, \operatorname{sym}^2 f \otimes \chi)$ extends to an entire function on the whole complex plane. In particular, $L(s, \operatorname{sym}^2 f \otimes \chi)$ has no pole at $s=1$. 
 
  We also define the twisted Rankin-Selberg $L$-function associated to $f$ and any Dirichlet character $\chi$ for $s \in \mc$ with $\Re(s) >1$ to be
\begin{align}
\label{Fdef}
  L(s,f\otimes f,  \chi) :=\sum_{\substack{n \geq 1}}\frac {\lambda^2_f(n)\chi(n)}{n^s}. 
\end{align}
   We deduce from \eqref{Lambdapkrel}, \eqref{TLsymexp} and \eqref{Fdef} that for any $s \in \mc$ with $\Re(s)>1$, 
\begin{align*}
  L(s,f \otimes f, \chi)=L(s, \chi)L(s, \operatorname{sym}^2 f \otimes \chi)L^{-1}(2s, \chi^2). 
\end{align*}
  Our discussions above imply that $L(s,f \otimes f, \chi)$ is meromorphic in $s$ in the entire complex plane.
 
  We end this section by including some results concerning sums over primes.
\begin{lemma}
\label{RS}
 Let $x \geq 2$ and let $\chi$ be a Dirichlet character modulo $q$. We have under GRH, 
\begin{align}
\label{lem2.7eq}
& \sum_{\substack{p \leq x  }}\lambda^2_f(p)\chi(p)\log p =
\begin{cases}
 x+O(x^{1/2}\log^2 (qx)),  \quad \text{$\chi$ principal}, \\
O(x^{1/2}\log^2 (qx)), \quad  \text{$\chi$ non-principal}.
\end{cases} \\
\label{sumchiest}   
  & S_f(x, \chi) := \sum_{2<p \leq x} \lambda^2_f(p)\chi(p) \ll x^{1/2}\log (qx), \quad  \text{$\chi$ non-principal}.
\end{align}   
\end{lemma}
\begin{proof}
  We denote for $\Re(s) \geq 2$,
\begin{align*}
\begin{split}
  -\frac {L'(s, \operatorname{sym}^2 f\otimes \chi)}{L(s, \operatorname{sym}^2 f\otimes \chi)} :=\sum_{n \geq 1}\frac {\Lambda_{\operatorname{sym}^2 f\otimes \chi}(n)}{n^s},
\end{split}
\end{align*}
 where we have by \eqref{alphalambdarel} and \eqref{TLsymexp},
\begin{align*}
\begin{split}
  \Lambda_{\operatorname{sym}^2 f\otimes \chi}(p)=(\alpha^2_p+\beta^2_p+1)\chi(p)\log p=(\lambda^2_f(p)-1)\chi(p)\log p.
\end{split}
\end{align*}
  We now apply the above with \cite[(5.49)]{iwakow} and \cite[Theorem 5.15]{iwakow} to $L(s, \operatorname{sym}^2 f \otimes \chi), L(s, \chi)$ to see that when $\chi$ is primitive, we have
\begin{align*}
\begin{split}
 \sum_{\substack {p \leq x}}(\lambda^2_f(p)-1) \chi (p) \log p
\ll &   x^{1/2} \log^{2} (qx). 
\end{split}
\end{align*}   
 and that
\begin{align*}
\begin{split}
 \sum_{\substack {p \leq x}}\chi (p) \log p
 =
\begin{cases}
 x+O(x^{1/2}\log^2 x),  \quad \text{$\chi$ principal}, \\
O(x^{1/2}\log^2 x), \quad  \text{$\chi$ non-principal}.
\end{cases} \\
\end{split}
\end{align*}    
  We deduce from the above that the relation given \eqref{lem2.7eq} is valid when $\chi$ is primitive.
  
  Now suppose that $\chi$ is a non-principal Dirichlet character modulo $q$ that is induced by the primitive Dirichlet character $\chi'$ modulo $q'|q$. Then we apply the above and \eqref{lambdabound} that
\begin{align*}
\begin{split}
 \sum_{\substack {p \leq x}}\lambda^2_f(p)\chi (p) \log p
= &   \sum_{\substack {p \leq x}}\lambda^2_f(p)\chi' (p) \log p+O(\sum_{\substack {p \leq x \\ p|q}}|\lambda^2_f(p)\chi' (p)| \log p). 
\end{split}
\end{align*}    
 The above implies that validity of \eqref{lem2.7eq}. The estimation given in \eqref{sumchiest} now follows from \eqref{lem2.7eq} and partial summation. 
  This completes the proof of the lemma.
\end{proof}

\subsection{Poisson Summation}
  Let $Z >1$ be a real parameter to be chosen later and write
     $\mu^2(d)=M_Z(d)+R_Z(d)$ where
\begin{equation}
\label{Mzdef}
    M_Z(d)=\sum_{\substack {l^2|d \\ l \leq Z \\ (l,2)=1}}\mu(l) \; \quad \mbox{and} \; \quad  R_Z(d)=\sum_{\substack {l^2|d \\ l >
    Z \\ (l,2)=1}}\mu(l).
\end{equation}

  The proof of Theorem \ref{quadraticmainthm} requires the following Poisson summation formula. 
\begin{lemma}
\label{Poissonsum} With the notation as above. For any Schwartz class function $\Phi$,  we have for any odd prime $p$, and any real $X,Z>0$,
\begin{align}
\label{PoissonsumMd}
    \sum_{\substack {d \\ (d, 2)=1} } M_Z(d)\leg {d}{p}\Phi \left( \frac {d}{X} \right)
  & = \frac {X}{2\sqrt{p}} \leg {2}{p}\sum_{\substack{ l \leq Z \\ (l, 2p)=1}} \frac {\mu(l)}{l^2}\sum_{k}(-1)^{k} \leg {k}{p} \widetilde{\Phi}\left(\frac {kX}{2l^2p}\right), 
\end{align}
  where $\widetilde{\Phi}$ is defined in \eqref{tildeWdef}.  
\end{lemma}
\begin{proof}
  It follows from \cite[Lemma 2.6]{sound1} that we have
\begin{align*}
    \sum_{\substack {d \\ (d, 2)=1} } M_Z(d)\leg {d}{p}\Phi \left( \frac {d}{X} \right)
   =& \frac {X}{2p} \leg {2}{p}\sum_{\substack{ l \leq Z \\ (l, 2p)=1}} \frac {\mu(l)}{l^2}\sum_{k}(-1)^{k} G_k(p) \widetilde{\Phi}\left(\frac {kX}{2l^2p}\right), 
\end{align*}  
  where $G_k(p)$ is a kind of Gauss sum defined in \cite[Section 2.2]{sound1}. Here one only needs to know that by \cite[Lemma 2.3]{sound1}, we have that $G_k(p)=\leg {k}{p}\sqrt{p}$. Substituting this into the expression above now allows us to obtain \eqref{PoissonsumMd}. This completes the proof of the lemma. 
\end{proof}
   We gather \cite[(3.9), (3.10)]{Gao} to see that for $\Phi$ as given in the statement of Lemma \ref{Poissonsum} that 
for all integers $j \geq 0$, $h \geq 1$ and all real $t$, 
\begin{align}
\label{bounds}
     \widetilde{\Phi}^{(j)}(t) \ll_{j} \frac {1}{(1+|t|)^{h}}. 
\end{align}
   
   We end this section by including a result from \cite[Lemma 3.5]{Gao}.
 \begin{lemma}
\label{Poissonsumoverk} 
 With the notation as above. We have for any real $A>0$,
\begin{align*}
   \sum^{\infty}_{k=1}(-1)^{k}\widetilde{\Phi}\left(\frac {k^2}{A}\right)=-\frac {\widetilde{\Phi}\left(0\right)}{2}+O \left( \frac {1}{A^{1/2}} \right).
\end{align*}
\end{lemma}

\section{Proof of Theorem~\ref{quadraticmainthm}}\label{s:realp}

  As $\Phi$ has compact support, we may define $\beta = \sup_{x \in \mathbb{R}} \{|x| : \Phi(x) > 0\}<\infty$. Recall the definitions of $M_Z(d)$ and $R_Z(d)$ from \eqref{Mzdef}. It follows that for $Z \in (0, \sqrt{\beta X}]$, we may write $M_{\Phi,f}(y, X,\delta) = M_{\Phi,Z,f}(y, X, \delta) + R_{\Phi,Z,f}(y,X,\delta)$, where
\begin{align}
\label{eq.MAp}
     M_{\Phi,Z,f}(y, X, \delta) &=\frac{\log X}{X^{1+\delta}} \sum_{\substack{p \in[yX,yX+X^{\delta}] \\ (p,2)=1}} \sum_{\substack{d \\ (d,2)=1}}M_Z(d)\Phi\left(\frac{d}{X}\right)  \leg{8d}{p}\lambda^2_f(p)\sqrt{p},\\
\label{eq.RAp}    
     R_{\Phi,Z,f}(y, X, \delta) &=\frac{\log X}{X^{1+\delta}} \sum_{\substack{p \in[yX,yX+X^{\delta}] \\ (p,2)=1}} \sum_{\substack{d \\ (d,2)=1}}R_Z(d)\Phi\left(\frac{d}{X}\right)  \leg{8d}{p}\lambda^2_f(p)\sqrt{p}.
\end{align}

\subsection{Estimation of $R_{\Phi,Z,f}(y,X, \delta)$}
  First we observe that for a given integer $d>0$, we have by \cite[Theorem 2.11]{MVa1} that for any $\varepsilon>0$, 
\begin{equation}\label{eq.sm}
    \left\lvert\sum_{\substack{l^2 \mid d \\ l > Z \\ (l,2)=1}} \mu(l) \right\rvert \ll \sum_{l \mid d} 1 \ll d^\varepsilon.
\end{equation}

  We now write $d = l^2b$ with $(b,2)=1$ in \eqref{eq.RAp} and apply \eqref{eq.sm} to see that
\begin{equation*}
    \left\lvert R_{\Phi,Z,f}(y, X, \delta)\right\rvert \ll \frac{\log X}{X^{\frac12+\delta-\varepsilon}}  \sum_{\substack{ l \in (Z,\sqrt{\beta X}] \\ (l,2)=1}} \sum_{\substack{b \leq \frac{\beta X}{l^2} \\ (b,2)=1} } \Phi\left(\frac{l^2b}{X}\right)\left|\sum_{\substack{p\in[yX,yX+X^{\delta}] \\ (p,2)=1 }}\leg{8l^2b}{p}\lambda^2_f(p)\frac {\sqrt{p}}{\sqrt{X}} \right|. 
\end{equation*}
 
  Observe that for any odd $d$, the symbol $\leg {8d}{\cdot}$ is a non-principal Dirichlet character of modulo $8d$. We then apply \eqref{sumchiest} and partial summation to see that under GRH, for any fixed $y\in\mathbb{R}_{>0}$, any $\varepsilon>0$ and $X$ large enough, 
\begin{equation*}
    \left|\sum_{\substack{p\in[yX,yX+X^{\delta}] \\ (p,2)=1 }}\leg{8l^2b}{p}\lambda^2_f(p)\frac {\sqrt{p}}{\sqrt{X}} \right| \ll y^{1+\varepsilon}X^{\frac12+\varepsilon}.
\end{equation*}
   
  We now set $Z = X^{\frac14}$ and proceed as in Section 4.1 of \cite{LOP25} to see that for $\varepsilon_0=(\delta-3/4)/5$, we have
\begin{equation}\label{eq.RllXe}
    |R_{\Phi,Z,f}(y,X,\delta)| \ll y^{1+\varepsilon_0}X^{-\varepsilon_0}.
\end{equation}
Using the estimation given above, and the fact that $M_{\Phi,f}(y, X,\delta) = M_{\Phi,Z,f}(y, X, \delta) + R_{\Phi,Z,f}(y,X,\delta)$, we obtain that
\begin{equation*}
\lim_{X\rightarrow\infty}M_{\Phi,f}(y,X,\delta)=\lim_{X\rightarrow\infty}M_{\Phi,Z,f}(y,X,\delta).
\end{equation*}

\subsection{Evaluation of $M_{\Phi,Z,f}(y,X, \delta)$}
\label{eq.anoMPA}

   We apply Lemma \ref{Poissonsum} to the sum over $d$ in \eqref{eq.MAp} to see that
\begin{align*}
\begin{split}
   M_{\Phi,Z,f}(y,X, \delta)   =& \frac{\log X}{2X^\delta} \sum_{\substack{p \in[yX,yX+X^{\delta}] \\ (p,2)=1}} \lambda^2_f(p)\sum_{\substack {l \leq Z \\  (l, 2p)=1}} \frac {\mu(l)}{l^2} \sum_{k \in
   \mz }(-1)^{k}  \leg {k}{p}\widetilde{\Phi}\left(\frac {kX}{2l^2p}\right) \\
    =& \frac{\log X}{2X^\delta} \sum_{\substack{p \in[yX,yX+X^{\delta}] \\ (p,2)=1}} \lambda^2_f(p)\sum_{\substack {l \leq Z \\  (l, 2)=1}} \frac {\mu(l)}{l^2} \sum_{k \in
   \mz }(-1)^{k}  \leg {k}{p}\widetilde{\Phi}\left(\frac {kX}{2l^2p}\right)
   \end{split}
\end{align*}
  where the last equality above follows from the observation that the condition $(l, p) = 1$ is void for sufficiently large $X$ since $l\leq Z = X^{\frac14} < p$. 

  We note from the above that the sum in $M_{\Phi,Z,f}(y,X, \delta)$ corresponding to $k=0$ is zero, so that we have
\begin{align*}
\begin{split}
   M_{\Phi,Z,f}(y,X, \delta)  
    =& \frac{\log X}{2X^\delta} \sum_{\substack{p \in[yX,yX+X^{\delta}] \\ (p,2)=1}} \lambda^2_f(p)\sum_{\substack {l \leq Z \\  (l, 2)=1}} \frac {\mu(l)}{l^2} \sum_{0 \neq k \in
   \mz }(-1)^{k}  \leg {k}{p}\widetilde{\Phi}\left(\frac {kX}{2l^2p}\right).
   \end{split}
\end{align*}

   We write $\square$ for a perfect square in $\mz$.  Now, the sums in $M_{\Phi,Z,f}(y,X, \delta)$
corresponding to the contribution of $k \neq 0, \square$ can be written as
$(\log X)R/(2X^{\delta})$, where $R$ is
\begin{align*}
 \sum_{\substack {l \leq Z \\  (l, 2)=1}} \frac {\mu(l)}{l^2} \sum_{\substack {k \in
   \mz \\ k \neq 0, \square}} & (-1)^{k}   \sum_{\substack{p \in[yX,yX+X^{\delta}] \\ (p,2)=1}} \lambda^2_f(p)  \leg {k}{p}\widetilde{\Phi}\left(\frac {kX}{2l^2p}\right).
\end{align*}

   Recall that we denote $\chi_{k}$ for the quadratic symbol $\leg {k}{\cdot}$ and we note that when $k$ is not a square, $\chi_{k}$ is a non-principle Dirichlet character modulo $|k|$ or $|4k|$. We now apply \eqref{sumchiest} and partial summation to see that
\begin{align*}
\begin{split}
 & \sum_{\substack{p \in[yX,yX+X^{\delta}] \\ (p,2)=1}} \lambda^2_f(p) \leg {k}{p} \widetilde{\Phi}\left(\frac {kX}{2l^2p}\right)\\
   & =\int\limits^{yX+X^{\delta}}_{yX}\widetilde{\Phi}\left(\frac {kX}{2l^2V}\right) \dif S_f \left( V, \chi_{k}\right)
    \\
   & \ll (yX)^{1/2}\log^2 \left( yX(|k|+2) \right)
    \left( 
   \left |\widetilde{\Phi}\left(\frac {k}{2l^2y}\right) \right |  +   \left |\widetilde{\Phi}\left(\frac {kX}{2l^2(yX+X^{\delta})}\right) \right | + \int\limits^{yX+X^{\delta}}_{yX}\frac {|k|X}{l^2V^2}\left |\widetilde{\Phi}'\left(\frac {kX}{2l^2V}\right) \right | \dif V \right).
\end{split}
\end{align*}

This gives raise to
\begin{align}
\label{Rest}
  R  \ll \sum_{\substack {l \leq Z}}\frac {1}{l^2} \left( R_1+R_2+R_3 \right),
\end{align}
    where
\[
  R_1  =  (yX)^{1/2} \sum_{\substack {k \in
   \mz \\ k \neq 0}} \log^2 \left( yX(|k|+2) \right) \left |\widetilde{\Phi}\left(\frac {k}{2l^2y}\right) \right |  , \]
\[   R_2  = (yX)^{1/2}\sum_{\substack {k \in
   \mz \\ k \neq 0}} \log^2 \left( yX(|k|+2) \right) \left |\widetilde{\Phi}\left(\frac {kX}{2l^2(yX+X^{\delta})}\right) \right |, \]
and
\begin{equation*}
   R_3 =  y^{1/2}X^{3/2}\int\limits^{yX+X^{\delta}}_{yX}\frac
   {1}{l^2V^{2}}  \sum_{\substack {k \in
   \mz \\ k \neq 0}} \log^2 \left( yX(|k|+2) \right)|k| \left |\widetilde{\Phi}'\left(\frac {kX}{2l^2V}\right) \right |\dif V.
\end{equation*}

   We now apply \eqref{bounds} with $h=2$ to see that
\begin{align}
\label{R1est}
\begin{split}
  R_1 \ll & (yX)^{1/2}\sum_{\substack {k \in
   \mz \\ 1 \leq |k| \leq yl^2}}\log^2 \left( yX(|k|+2) \right)+(yX)^{1/2}\sum_{\substack {k \in
   \mz \\  |k| > yl^2}}\log^2 \left( yX(|k|+1) \right)\left ( \frac {l^2y}{k}\right )^{2} \\
 \ll&  (yX)^{1/2+\varepsilon}yl^2.
\end{split}
\end{align}
  Similarly, we have
\begin{align}
\label{R2est}
\begin{split}
  R_2  \ll&  (yX)^{1/2+\varepsilon}\frac {yX+X^{\delta}}{X}l^2 \ll (yX)^{1/2+\varepsilon}yl^2, \\
  R_3  \ll &  \frac {(yX)^{1/2+\varepsilon}l^2}{X} \int\limits^{yX+X^{\delta}}_{yX}1 \dif V \ll \frac {(yX)^{1/2+\varepsilon}l^2X^{\delta}}{X}. 
\end{split}
\end{align}

   We apply \eqref{R1est} and \eqref{R2est} into \eqref{Rest} to see that
\begin{equation*}
  R \ll  (yX)^{1/2+\varepsilon}yZ+\frac {(yX)^{1/2+\varepsilon}ZX^{\delta}}{X}.
\end{equation*}

Thus we conclude that the contribution of $k \neq 0, \square$ to $M_{\Phi,Z,f}(y,X, \delta)$ is 
\begin{equation}
\label{error4}
 \ll  \frac {(yX)^{1/2+\varepsilon}yZ}{X^{\delta}}+\frac {(yX)^{1/2+\varepsilon}Z}{X},
\end{equation}
 for any $\varepsilon>0$.  

Recall from the discussion preceding \eqref{eq.RllXe} that we set
$Z = X^{\frac14}$ and that we have $\delta>3/4$. We then deduce that the expression in \eqref{error4} vanishes in the limit as $X\rightarrow\infty$, so that
\begin{equation*}
    \lim_{X\rightarrow\infty}M_{\Phi,Z,f}(y,X,\delta) =  \lim_{X\rightarrow\infty}\frac{\log X}{2X^\delta}\sum_{\substack{p \in[yX,yX+X^{\delta}] \\ (p,2)=1 }}\lambda^2_f(p)\sum_{\substack {l \leq Z \\ (l,2)=1  }} \frac {\mu(l)}{l^2} \sum_{\substack{k \in
   \mz \\ k \neq 0 \\ k =\square }}(-1)^{k}    \leg {k}{p}\widetilde{\Phi}\left(\frac {kX}{2l^2p}\right).
\end{equation*}

     By a change of variables $k \mapsto k^2$, we deduce that
\begin{align}
\label{MS}
\begin{split}
  \lim_{X\rightarrow\infty}M_{\Phi,Z,f}(y,X,\delta) = &  \lim_{X\rightarrow\infty}\frac{\log X}{2X^\delta}\sum_{\substack{p \in[yX,yX+X^{\delta}] \\ (p,2)=1}}\lambda^2_f(p)\sum_{\substack {l \leq Z \\ (l,2)=1  }} \frac {\mu(l)}{l^2} \sum^{\infty}_{\substack{k=1 \\ (k,p)=1}}(-1)^{k}\widetilde{\Phi}\left(\frac {k^2X}{2l^2p}\right)\\
 =: &\lim_{X\rightarrow\infty}S-\lim_{X\rightarrow\infty}S', 
\end{split}
\end{align}
   where
\begin{align*}
\begin{split}
  S =& \frac{\log X}{2X^\delta}\sum_{\substack{p \in[yX,yX+X^{\delta}] \\ (p,2)=1}}\lambda^2_f(p)\sum_{\substack {l \leq Z \\ (l,2)=1  }} \frac {\mu(l)}{l^2} \sum^{\infty}_{\substack{k=1 }}(-1)^{k}\widetilde{\Phi}\left(\frac {k^2X}{2l^2p}\right), \\
   S' =&\frac{\log X}{2X^\delta}\sum_{\substack{p \in[yX,yX+X^{\delta}] \\ (p,2)=1}}\lambda^2_f(p)\sum_{\substack {l \leq Z \\ (l,2)=1  }} \frac {\mu(l)}{l^2} \sum^{\infty}_{\substack{k=1 }}(-1)^{k}\widetilde{\Phi}\left(\frac {k^2pX}{2l^2}\right).
\end{split}
\end{align*}

    We now estimate $S'$ by applying \eqref{bounds} with $h=1$ to see that
\begin{align*}
   \sum^{\infty}_{\substack{k=1 }}(-1)^{k}\widetilde{\Phi}\left(\frac {k^2pX}{2l^2}\right) \ll
   \sum^{\infty}_{\substack{k=1 }}\frac {l^2}{k^2 X p} \ll \frac {l^2}{Xp}.
\end{align*}

    From this we deduce that
\begin{align*}
   S' \ll \frac{(\log X)^2Z}{X^{1+\delta}}.
\end{align*}
  As $Z = X^{1/4}$, we infer from the above and \eqref{MS} that  
\begin{align*}
\begin{split}
  \lim_{X\rightarrow\infty}M_{\Phi,Z,f}(y,X,\delta) = & \lim_{X\rightarrow\infty}S.
\end{split}
\end{align*}

  We now evaluate $S$ by noting that
\begin{align*}
\begin{split}
  \sum^{\infty}_{\substack{k=1 }}(-1)^{k}\widetilde{\Phi}\left(\frac {k^2X}{2l^2p}\right) 
=& -\frac {\widetilde{\Phi}(0)}{2}+\frac 12\sum^{\infty}_{k=-\infty}(-1)^{k} \widetilde{\Phi}\left(\frac {k^2X}{2l^2p}\right) \\
=: & -\frac {\widetilde{\Phi}(0)}{2}+\frac 12T(X, l, p),
\end{split}
\end{align*}
 where by Lemma \ref{Poissonsumoverk}, we have
\begin{align}
\label{Tbound}
\begin{split}
  T(X, l, p) \ll \Big (\frac {X}{l^2p} \Big )^{1/2}. 
\end{split}
\end{align} 

   We thus deduce from the above that
\begin{align}
\label{Sexp}
\begin{split}
  S =& \frac{\log X}{4X^\delta}\sum_{\substack{p \in[yX,yX+X^{\delta}] \\ (p,2)=1}}\lambda^2_f(p)\sum_{\substack {l \leq Z \\ (l,2)=1  }} \frac {\mu(l)}{l^2} (-\widetilde{\Phi}(0)+T(X, l, p)) \\
=& \frac{\log X}{4X^\delta}\sum_{\substack{p \in[yX,yX+X^{\delta}] \\ (p,2)=1}}\lambda^2_f(p)\sum_{\substack {(l,2)=1  }}\frac {\mu(l)}{l^2} (-\widetilde{\Phi}(0)+T(X, l, p))  \\
&+ \frac{\log X}{4X^\delta}\sum_{\substack{p \in[yX,yX+X^{\delta}] \\ (p,2)=1}}\lambda^2_f(p)\sum_{\substack {l > Z \\ (l,2)=1  }} \frac {\mu(l)}{l^2} (-\widetilde{\Phi}(0)+T(X, l, p))  \\
=&  \frac{\log X}{4X^\delta}\sum_{\substack{p \in[yX,yX+X^{\delta}] \\ (p,2)=1}}\lambda^2_f(p)\sum_{\substack {(l,2)=1  }}\frac {\mu(l)}{l^2} (-\widetilde{\Phi}(0)+T(X, l, p)) \\
&+ \frac{\log X}{4X^\delta}\sum_{\substack{p \in[yX,yX+X^{\delta}] \\ (p,2)=1}}\lambda^2_f(p)(\frac {1}{Z}+\frac {X^{1/2}}{Z^{2}p^{1/2}}).
\end{split}
\end{align}

  We deduce from \eqref{lem2.7eq} by setting $\chi$ to be the principal Dirichlet character modulo $1$ there to see that
\begin{align*}
& \sum_{\substack{p \leq x  }}\lambda^2_f(p)\log p =
 x+O(x^{1/2}\log^2 x).
\end{align*}      
   It follows from this and partial summation that we have for any $y\in\mathbb{R}_{>0}$ and $\delta\in(\frac34,1)$, 
\begin{align}
\label{sumvarpi}
\begin{split}
  \sum_{\substack{p \in[yX,yX+X^{\delta}] \\ (p,2)=1}}\lambda^2_f(p)=& \frac {X^{\delta}}{\log X}+o(\frac {X^{\delta}}{\log X}), \\
  \sum_{\substack{p \in[yX,yX+X^{\delta}] \\ (p,2)=1}}\lambda^2_f(p)p^{-1/2} \ll & (yX)^{-1/2} \sum_{\substack{p \in[yX,yX+X^{\delta}] \\ (p,2)=1}}\lambda^2_f(p) \ll (yX)^{-1/2}\frac {X^{\delta}}{\log X}. 
\end{split}
\end{align}

   Recall that $Z=X^{1/4}$. The above then implies that
\begin{align*}
\begin{split}
 \lim_{X \rightarrow \infty} \frac{\log X}{4X^\delta}\sum_{\substack{p \in[yX,yX+X^{\delta}] \\ (p,2)=1}}(\frac {1}{Z}+\frac {X^{1/2}}{Z^{2}p^{1/2}})=0.
\end{split}
\end{align*}
 
   We conclude from the above and \eqref{Sexp} that 
\begin{align*}
\begin{split}
 \lim_{X \rightarrow \infty} S 
=&  \lim_{X \rightarrow \infty} \frac{\log X}{4X^\delta}\sum_{\substack{p \in[yX,yX+X^{\delta}] \\ (p,2)=1}}\lambda^2_f(p)\sum_{\substack {(l,2)=1  }}\frac {\mu(l)}{l^2} (-\widetilde{\Phi}(0)+T(X, l, p)) . 
\end{split}
\end{align*}

  We apply \eqref{Tbound} and the Cauchy criterion for uniform convergence to see that the series
\begin{align*}
\begin{split}
 \sum_{\substack {(l,2)=1 }} \frac {\mu(l)}{l^2} (-\widetilde{\Phi}(0)+T(X, l, p))
\end{split}
\end{align*} 
  converges uniformly and hence is a continuous function of $p$. We then argue similar to the proof of \cite[Lemma 2.9]{LOP25} upon using \eqref{sumvarpi} to see that under GRH, we have
\begin{align*}
\begin{split}
 M_{\Phi,f} (y, \delta) = \lim_{X\rightarrow\infty}M_{\Phi,f}(y,X,\delta) = \lim_{X \rightarrow \infty} S 
=&  \frac{1}{4}\sum_{\substack {(l,2)=1 }} \frac {\mu(l)}{l^2}\sum_{\substack{k \in
   \mz \\ k \neq 0  }}(-1)^{k}   \widetilde{\Phi}\left(\frac {k^2}{2yl^2}\right). 
\end{split}
\end{align*}
  The above establishes \eqref{quaddensity}.   The limits in \eqref{eq.1leveldensity1} can be computed in exactly the same way as that in the proof of 
  \cite[Corollary 1.3]{LOP25}. This hence completes the proof of Theorem \ref{quadraticmainthm}. \newline

\noindent{\bf Acknowledgments.} P. G. is supported in part by NSFC grant 12471003.

\bibliography{biblio}

\begin{bibdiv}
\begin{biblist}

\bib{D}{article}{
      author={Deligne, P.},
       title={La conjecture de {Weil. I.}},
        date={1974},
     journal={Inst. Hautes Etudes Sci. Publ. Math.},
      volume={43},
       pages={273\ndash 307},
}

\bib{Gao}{article}{
      author={Gao, P.},
       title={$n$-level density of the low-lying zeros of quadratic {D}irichlet
  {$L$}-functions},
        date={2014},
     journal={Int. Math. Res. Not.},
      volume={2014},
      number={6},
       pages={1699 \ndash 1728},
}

\bib{HLOP25}{article}{
      author={He, Y.-H.},
      author={Lee, K.-H.},
      author={Oliver, T.},
      author={Pozdnyakov, A.},
       title={Murmurations of elliptic curves},
        date={2025},
     journal={Exp. Math.},
      volume={34},
      number={3},
       pages={528\ndash 540},
}

\bib{iwakow}{book}{
      author={Iwaniec, H.},
      author={Kowalski, E.},
       title={{A}nalytic {N}umber {T}heory},
      series={American Mathematical Society Colloquium Publications},
   publisher={American Mathematical Society},
     address={Providence},
        date={2004},
      volume={53},
}

\bib{KS1}{article}{
      author={Katz, N.},
      author={Sarnak, P.},
       title={Zeros of zeta functions and symmetries},
        date={1999},
     journal={Bull. Amer. Math. Soc.},
      volume={36},
      number={1},
       pages={1\ndash  26},
}

\bib{K&S}{book}{
      author={Katz, N.},
      author={Sarnak, P.},
       title={Random matrices, frobenius eigenvalues, and monodromy},
      series={American Mathematical Society Colloquium Publications},
   publisher={American Mathematical Society},
     address={Providence},
        date={1999},
      volume={45},
}

\bib{LOP25}{article}{
      author={Lee, K.-H.},
      author={Oliver, T.},
      author={Pozdnyakov, A.},
       title={Murmurations of {D}irichlet characters},
        date={2025},
     journal={Int. Math. Res. Not. IMRN},
      number={1},
       pages={Paper No. rnae277, 28},
}

\bib{MVa1}{book}{
      author={Montgomery, H.~L.},
      author={Vaughan, R.~C.},
       title={{M}ultiplicative number theory. {I}. {C}lassical theory},
      series={Cambridge Studies in Advanced Mathematics},
   publisher={Cambridge University Press},
     address={Cambridge},
        date={2007},
      volume={97},
}

\bib{Sarnak23}{article}{
      author={Sarnak, P.},
       title={Letter to sutherland and zubrilina},
        date={2023},
        note={https://publications.ias.edu/sarnak/paper/2726},
}

\bib{Shimura}{article}{
      author={Shimura, G.},
       title={On the holomorphy of certain {D}irichlet series},
        date={1975},
     journal={Proc. London Math. Soc. (3)},
      volume={31},
      number={1},
       pages={79\ndash 98},
}

\bib{sound1}{article}{
      author={Soundararajan, K.},
       title={Nonvanishing of quadratic {D}irichlet {$L$}-functions at
  $s=\frac{1}{2}$},
        date={2000},
     journal={Ann. of Math. (2)},
      volume={152},
      number={2},
       pages={447\ndash 488},
}

\bib{Zubrilina25}{article}{
      author={Zubrilina, N.},
       title={Murmurations},
        date={2025},
     journal={Invent. Math.},
      volume={241},
      number={3},
       pages={627\ndash 680},
}

\end{biblist}
\end{bibdiv}
\bibliographystyle{amsxport}

\vspace*{.5cm}

\end{document}